\documentclass[11pt,a4paper,oneside,reqno]{amsart}

\usepackage[T1]{fontenc}
\usepackage{lmodern}
\usepackage{amssymb}
\usepackage{mathtools}
\usepackage[margin=28mm]{geometry}
\usepackage[expansion=false]{microtype}
\usepackage[hidelinks,pdfencoding=auto]{hyperref}
\hypersetup{
  pdftitle={Sharp growth of Sobolev norms for the defocusing cubic NLS on the square torus},
  pdfauthor={Xi Chen},
  pdfsubject={Research announcement}}

\newtheorem{theorem}{Theorem}
\numberwithin{equation}{section}
\newcommand{\T}{\mathbb T}
\newcommand{\Z}{\mathbb Z}
\newcommand{\R}{\mathbb R}
\newcommand{\A}{\mathcal A}
\newcommand{\eps}{\varepsilon}
\newcommand{\Hs}[1]{\|#1\|_{H^s}}
\newcommand{\tr}{\mathrm{tr}}
\newcommand{\diag}{\mathrm{diag}}
\newcommand{\ax}{\mathrm{ax}}

\title[Sharp growth of Sobolev norms for the cubic NLS]
{A note on the sharp growth of Sobolev norms for the 
defocusing cubic NLS on the square torus}
\author{Xi Chen}
\address{Department of Mathematics and Computer Science, University of Basel}
\email{xi01.chen@unibas.ch}
\date{}

\begin{document}

\begin{abstract}
In this note, we announce the construction of a smooth solution $u$ of the
defocusing cubic nonlinear Schr\"odinger equation on the square
torus such that $\|u(t)\|_{H^s}\to\infty$ as $t\to+\infty$
for every $s>1$. Moreover, there exists a sequence of times
$t_q\to+\infty$, independent of $s$, along which the ratio
$\log\|u(t_q)\|_{H^s}/\log t_q$ tends to $s-1$ for every $s>1$.
This disproves Bourgain's conjecture of subpolynomial growth.
The exponent $s-1$ is sharp, since the $H^s$ norm of every
smooth solution grows at most like $t^{s-1}$.
\end{abstract}

\maketitle

\section{Bourgain's conjecture and the main results}

We consider the defocusing cubic nonlinear Schr\"odinger
equation (NLS) on the square torus $\T^2$,
\begin{equation}\label{nls}
 i\partial_t u+\Delta u=|u|^2u,\qquad
 u(0)=u_0,\qquad (t,x,y)\in\R\times\T^2.
\end{equation}
Here $\T\coloneqq\R/(2\pi\Z)$ and
$\Delta\coloneqq\partial_x^2+\partial_y^2$. Global well-posedness of \eqref{nls} in $H^s(\T^2)$ was already known for
$s\ge1$. Conservation of
mass and energy gives a uniform bound on $\|u(t)\|_{H^1}$.
For $s>1$, the
estimate given in \cite[(5.8)]{B} was
$\Hs{u(t)}\lesssim t^{C(s-1)}\Hs{u_0}$ as $t\to \infty$,
for some $C>0$.\\\\
Bourgain's first question
\cite[p.~43]{B} was whether, for some $s>1$, one can find
$u_0\in H^s(\T^2)$ such that $\limsup_{t \to \infty}\Hs{u(t)}=\infty$, and if so, how fast this norm could grow. He then conjectured that, for $s>1$,
\begin{equation}\label{conj}
             \Hs{u(t)}\lesssim t^\eps\Hs{u(0)}
             \qquad\text{for every }\eps>0
\end{equation}
as $t\to \infty$, with $u_0\in H^s(\T^2)$ fixed and the implicit
constant independent of $t$ \cite[(5.10)]{B}.\\\\
In \cite{C0} we answered the first question affirmatively on
$\T^2$ for each fixed $s>1$, and the $H^s$ norm in those examples can tend to infinity
arbitrarily slowly. We now show that \eqref{conj} fails
even for smooth initial data. For instance, the $H^2$ norm of
every smooth solution grows at most linearly, and there is a
smooth solution for which it exceeds $t^{1-\eps}$ at arbitrarily
large times for every $\eps>0$. For this same solution we can
find a sequence of times along which the growth exponent is
$s-1$ for every real $s>1$.

\begin{theorem}\label{one}
There exists $u_0\in C^\infty(\T^2)$ such that the global solution
of \eqref{nls} satisfies
\begin{equation}\label{div}
          \lim_{t\to+\infty}\Hs{u(t)}=+\infty
                         \qquad\text{for every }s>1 .
\end{equation}
For this solution there is a sequence of times $t_q>1$, $q=1,2,\ldots$,
tending to infinity such that, for every $s>1$,
\begin{equation}\label{rate}
          \lim_{q\to\infty}\frac{\log\Hs{u(t_q)}}{\log t_q}=s-1 .
\end{equation}
\end{theorem}
We also establish the following bound for smooth solutions to \eqref{nls}.
\begin{theorem}\label{all}
For every smooth solution of \eqref{nls} and every real $s>1$,
\begin{equation}\label{upper}
            \Hs{u(t)}\le C(s,u_0)(1+|t|)^{s-1}.
\end{equation}
\end{theorem}
Divergence alone, as in \eqref{div}, would be consistent with
Bourgain's conjecture \eqref{conj}. The rate in \eqref{rate} disproves it.
Indeed, the solution of Theorem~\ref{one} satisfies, for every
$s>1$ and $0<\eps<s-1$,
\[
     t_q^{-\eps}\Hs{u(t_q)}\longrightarrow\infty\qquad(q\to\infty).
\]
Thus \eqref{conj} fails even if the constant is allowed to depend
on the entire initial datum. In view of \eqref{upper}, the exponent
in \eqref{rate} is sharp.\\\\
Full proofs of Theorem \ref{one} and Theorem \ref{all} are in \cite{C}.

\subsection*{Earlier work}
For each $s>1$, Colliander, Keel, Staffilani, Takaoka
and Tao \cite{CKSTT} constructed smooth solutions of \eqref{nls}
whose $H^s$ norm is arbitrarily small initially and arbitrarily
large at a later time. Guardia and Kaloshin \cite{GK} showed that,
given any large $G$, one can increase the norm by a factor of at
least $G$ in time at most $G^{c(s)}$, where $c(s)>0$ depends only
on $s$. As they observed, the initial datum depends on $G$, so this
leaves open the possibility of \eqref{conj} for each fixed datum.\\\\
Hani \cite{H} studied how to pass from arbitrarily large finite
growth to an unbounded orbit for a class of equations that includes
the resonant cubic NLS. On $\R\times\T^d$, $2\le d\le4$, Hani,
Pausader, Tzvetkov and Visciglia \cite{HPTV} obtained unbounded
Sobolev norms at high regularity by modified scattering.\\\\
For \eqref{nls} we proved in \cite{C0} that, given $s>1$, one can
choose $u_0\in H^s$ so that $\Hs{u(t)}$ tends to infinity, with
arbitrarily slow growth. The difficulty with smooth data is already
apparent at the $q$th step of the construction. We want to make an
arbitrarily small change in the initial datum in $H^{q+4}$ and still
produce a large $H^{1+1/q}$ norm at a later time. This is why we
pass through many intermediate frequencies at each step. The time
spent in doing so determines the exponent in \eqref{rate}.

\subsection*{Notation}
We use normalized measure $d\mu\coloneqq(2\pi)^{-2}\,dx\,dy$
on $\T^2$. For $k\in\Z^2$ with components $k_x,k_y$, put
$\langle k\rangle\coloneqq(1+|k|^2)^{1/2}$. For smooth $f$ we write
\[
 \widehat f(k)\coloneqq\int_{\T^2} f(x,y)e^{-i(k_x x+k_y y)}\,d\mu,
 \qquad
 \Hs{f}^2\coloneqq\sum_{k\in\Z^2}\langle k\rangle^{2s}|\widehat f(k)|^2.
\]
For $0\le\eta\le1$ define the weighted Wiener norm
\[
 \|f\|_{\A^\eta}\coloneqq\sum_{k\in\Z^2}(1+|k|)^\eta|\widehat f(k)|.
\]
We write $X\lesssim Y$ or $X=O(Y)$ if $|X|\le C|Y|$ for a
constant $C>0$ independent of the variable under consideration.
Subscripts indicate dependence on fixed parameters. We write
$X\asymp Y$ if $X\lesssim Y$ and $Y\lesssim X$, and $X=o(Y)$
if $X/Y\to0$.

\subsection*{A refinement of Theorem~\ref{one}}
Call a function on $\T^2$ \emph{axial} if it depends only on $x$.
There is an absolute $\delta>0$ such that we can choose $u_0$
in any $C^\infty$ neighborhood of any smooth axial function $f$
with $\|f\|_{\A^1}<\delta$. Taking $f=0$, we can make $u_0$
arbitrarily small in any prescribed finite collection of Sobolev
norms \cite[Theorems~1.1--1.2]{C}.\\\\
We can say more about the growth on either side of $t_q$.
In the interval leading up to $t_q$ the norm grows with the
optimal exponent. In the interval that follows, its logarithm
changes very little. More precisely, with the same freedom in
the choice of $u_0$, there are
numbers $\alpha_q>0$ with $\alpha_q\to0$ and
$t_q^{\alpha_q}\to\infty$ such that, for every fixed $s>1$,
\begin{equation}\label{intervals}
 \Hs{u(t)}=
 \begin{cases}
       t^{s-1+o(1)},   & t_q^{\alpha_q}\le t\le t_q,\\[2pt]
       t_q^{s-1+o(1)}, & t_q\le t\le t_q^q .
 \end{cases}
\end{equation}
Here $o(1)$ tends to zero as $q\to\infty$, uniformly on the
indicated intervals. See \cite[(1.4) and (8.6)]{C}, where $t_q$
is denoted by $b_q$. Between $t_q$ and $t_q^q$, for instance,
$\log t$ increases by a factor of $q$ while $\log\Hs{u(t)}$ varies
by only $o(\log t_q)$. In particular,
\[
 \liminf_{t\to+\infty}\frac{\log\Hs{u(t)}}{\log t}=0,\qquad
 \limsup_{t\to+\infty}\frac{\log\Hs{u(t)}}{\log t}=s-1 .
\]
The ratio tends to zero along $t_q^q$, even though the norm
itself tends to infinity. For $0<\lambda<1$ it tends to
$\lambda(s-1)$ along $t_q^{1/\lambda}$.

\section{A finite cascade}

For each $q$, a single Fourier coefficient of $u$ gives a lower
bound for $\Hs{u(t)}$ valid for all $t\ge2t_q$. To state it, write
$\widehat f(t,k)\coloneqq\widehat{f(t,\cdot)}(k)$ for the spatial
Fourier coefficients of a time-dependent function $f$. By
\cite[\S8.1]{C}, there are nonzero horizontal frequencies
$k_q\in\Z\times\{0\}$, with $|k_q|\to\infty$, such that
\begin{equation}\label{mode}
 |k_q|\,|\widehat u(t,k_q)|
     \ge |k_q|^{-1/(2q)}
                      \qquad\text{for all }t\ge 2t_q .
\end{equation}
Thus $\Hs{u(t)}\ge|k_q|^{s-1-1/(2q)}$ on this half-line.
For each fixed $s>1$ the right-hand side tends to infinity with
$q$. This requires very little kinetic energy at high frequencies.
Indeed, if we write
\[
 E_{\ge R}(t)\coloneqq\sum_{|k|\ge R}|k|^2|\widehat u(t,k)|^2,
 \qquad R>0,
\]
the lower bound on the tail furnished by \eqref{mode} is
$E_{\ge |k_q|}(t)\ge|k_q|^{-1/q}$.\\\\
We cannot simply put these coefficients into the initial datum.
The $q$th one alone would contribute at least $|k_q|^{m-1-1/(2q)}$
to its $H^m$ norm for any $m>1$. We have to generate it in the
course of the evolution and then keep it from becoming too small.

\subsection*{The role of the horizontal axis}
The Fourier support of an axial function lies on the line $k_y=0$.
We call the frequencies with $k_y\ne0$ \emph{transverse}. As in
\cite{C0}, we use the fact that on axial functions \eqref{nls}
reduces to the integrable cubic NLS on the circle. In Birkhoff coordinates the modulus of each
coordinate is conserved \cite{GrK}. Let $\Psi$ be the map of
\cite[\S3]{C} sending a sufficiently small absolutely summable
sequence $z$ of Birkhoff coordinates to the corresponding axial
state. For a smooth axial state $f$ near zero, set
\[
 z_j(f)\coloneqq(\Psi^{-1}f)_j,\qquad I_j\coloneqq|z_j(f)|^2
 \quad(j\in\Z),\qquad I\coloneqq(I_j)_{j\in\Z}.
\]
The Hamiltonian depends only on the actions $I_j$. For the
original equation the Hamiltonian and the frequencies are
\[
 \mathcal H_{\ax}(I)\coloneqq\frac{1}{2\pi}\int_{\T}
 \left(|\partial_x f|^2+\tfrac12|f|^4\right)dx,\qquad
 \omega_j(I)\coloneqq\partial_{I_j}\mathcal H_{\ax}(I).
\]
Thus the axial solution $A$ with $A(0)=f$ satisfies
$z_j(A(t))=z_j(f)e^{-i\omega_j(I)t}$. The frequencies here include
the common rotation removed by the mass gauge in \cite[\S3]{C}.
Our construction uses transverse modes to create a new axial action.
We then have to recover a lower bound for an ordinary Fourier
coefficient from the size of that action.\\\\
Suppose $A$ has only finitely many nonzero Birkhoff coordinates and
$0<\sum_j(1+|j|)|z_j(A(0))|<\delta_0$ for a sufficiently small absolute
constant $\delta_0>0$. Varying their phases gives the torus
\[
 \mathcal T_A\coloneqq
 \{\Psi(z)\mid |z_j|=|z_j(A(0))|\ \text{for every }j\in\Z\}.
\]
Fix an integer $m\ge4$ and $1<\sigma\le2$. By
\cite[Proposition~7.6]{C}, for a sequence of integers $J\to\infty$
there are smooth solutions $U_J$ of \eqref{nls} and axial solutions
$\widetilde A_J$ on larger finite-dimensional tori such that
\begin{equation}\label{extension}
 \begin{split}
 \|U_J(0)-A(0)\|_{H^m}&\longrightarrow0,\\
 \sup_{t\ge0}\|U_J(t)-\widetilde A_J(t)\|_{\A^1}&\longrightarrow0,\\
 \inf_{f\in\mathcal T_{\widetilde A_J}}\|f\|_{H^\sigma}&\longrightarrow\infty .
 \end{split}
\end{equation}
For each fixed $J$, $U_J(t)-\widetilde A_J(t)$ tends to zero
exponentially in every Sobolev norm as $t\to+\infty$.
We call this construction a \emph{finite extension} of $A$.
The infimum in \eqref{extension} is essential. The next extension
changes the angular velocities, so the lower bound must hold for
every choice of phases.

\subsection*{The geometry of the transfer}
An extension of depth $J$ involves $J$ successive increases in
frequency. The geometry comes from the resonance condition. Four
frequencies $\xi_1,\ldots,\xi_4\in\Z^2$ with $\xi_1+\xi_2=\xi_3+\xi_4$
are resonant precisely when $(\xi_1-\xi_4)\cdot(\xi_2-\xi_4)=0$.
Identify the plane with $\mathbb C$ and choose a Gaussian integer
$\xi_*$ with positive even coordinates. At level $n$ the four
principal positions are
\[
 \xi_{n,j}\coloneqq(1+i)^n i^j\xi_*,
 \qquad 0\le n\le J,\quad j=0,1,2,3 .
\]
Neighboring vectors are perpendicular. For $n<J$ their sum is
a vector at level $n+1$, longer by a factor of $\sqrt2$.
To reach the horizontal axis, we split a position $(h_1,h_2)$
into two perpendicular vectors,
\[
 (h_1,h_2)=\tfrac{h_1+h_2}{2}(1,1)+\tfrac{h_1-h_2}{2}(1,-1).
\]
Each summand added to its reflection in the horizontal axis gives
a horizontal vector. To separate the desired interactions from
other resonances, we dilate this configuration by a large integer
$N$ and use several copies of each position $(h_1,h_2)$ at
frequencies $(Nh_1+\nu,\pm Nh_2)$, with small integer offsets $\nu$.\\\\
Fix $a,\theta>0$ and $0<\tau<1$ before choosing $J$. We take
$e^{aJ}\le N\le 2e^{aJ}$ and $|\xi_*|$ at most polynomial in $J$.
The leading frequency scale and the incoming amplitude at level $n$
in the finite system of \cite[\S4]{C} are
\begin{equation}\label{scales}
 L_n\coloneqq 2^{n/2}N|\xi_*|,\qquad
 r_n\coloneqq 2^{-n/2}\tau^n e^{-\theta J},\qquad 0\le n\le J .
\end{equation}
For one principal position and one sign of the vertical frequency,
$r_n^2$ is the sum of the squared amplitudes over all its copies.
Summing over all four positions and both signs gives a kinetic
energy of $8(L_n r_n)^2$ to leading order. For $n<J$, a fraction
$\tau^2$ passes to level $n+1$.\\\\
To see why we use so many levels, compare two norms of the
reference motion. The initial $H^m$ norm of the modes at level
zero is of order $L_0^m r_0$. When the transfer reaches level $J$,
the $H^\sigma$ norm of the modes there is of order
\[
        L_J^\sigma r_J
        = L_0^\sigma r_0\,\big(2^{(\sigma-1)/2}\tau\big)^J .
\]
Since $r_0=e^{-\theta J}$ and $\log L_0=aJ+O(\log J)$, the initial
cost tends to zero and the final contribution tends to infinity
provided
\[
           ma<\theta<\tfrac{\sigma-1}{2}\log2+\log\tau .
\]
For $\sigma$ close to one, even a small fixed loss at each
transfer would offset the gain in frequency. We therefore need
the freedom to take $\tau$ arbitrarily close to one.\\\\
With the parameters chosen in \cite[\S7.3]{C}, a transfer at
level $n$ takes place on the time scale
\begin{equation}\label{clock}
      T_n\coloneqq 2^{n/2}\exp\!\big((2\theta-6a/5)J\big).
\end{equation}
At levels $n<J$ the remaining fraction $1-\tau^2$ of the incoming
energy goes to the axis via the diagonals. At level $J$ all the
energy takes this route.\\\\
The last transfer is particularly simple. Choose a large constant
$\Lambda>0$ before fixing $J$, and set
$\zeta\coloneqq\Lambda J(t/T_J-3)$. For $2.7T_J\le t\le3.3T_J$
the principal transverse, diagonal and axial modes of the reference
motion have normalized amplitudes
\[
 \phi_{\tr}(\zeta)\coloneqq\frac{1-\tanh\zeta}{2},\quad
 \phi_{\diag}(\zeta)\coloneqq\frac{1}{\sqrt2\cosh\zeta},\quad
 \phi_{\ax}(\zeta)\coloneqq\frac{1+\tanh\zeta}{2}.
\]
For a principal position with $M$ copies, the amplitudes of the
individual modes are $r_J\phi_{\tr}/\sqrt M$,
$r_J\phi_{\diag}/\sqrt{3M}$ and $r_J\phi_{\ax}/\sqrt{3M}$,
respectively. Since $\phi_{\tr}+\phi_{\ax}=1$, we have
$\max\{\phi_{\tr},\phi_{\ax}\}\ge1/2$ throughout the transfer.
The cutoffs at the ends of the pulse preserve the sum. At earlier
levels the sum during the transfer to the axis is $\sqrt{1-\tau^2}$.\\\\
Lemma~7.5 of \cite{C} compares these amplitudes with
$|\widehat U_J(t,k)|$ at the selected high frequencies for all
$t\ge0$. The comparison is uniform in time and holds on the
terminal torus for every choice of phases. This gives a lower
bound for a pair of modes at each level.

\subsection*{Realizing the transfers in the cubic NLS}
In the reference motion we are free to prescribe when a mode
receives energy and when it gives it up. In \eqref{nls} the
timing of both events must be determined by the initial datum.
The extra degrees of freedom we use for this purpose are the
angles of the axial solution.\\\\
Write $w_k(t)$ for the
complex amplitude of the mode $k\in\Z^2$ before normalization.
In the finite system an interaction of three modes $j,k,\ell\in\Z^2$
with complex coefficient $\kappa(t)$ contributes
\[
  \dot w_j=-\overline{\kappa(t)}w_\ell\overline{w_k},\quad
  \dot w_k=-\overline{\kappa(t)}w_\ell\overline{w_j},\quad
  \dot w_\ell=\kappa(t)w_jw_k .
\]
Here the dot denotes differentiation in physical time. We sum
over the selected triples and their reflections. For $0<n<J$,
level $n$ has received its amplitude by $1.8T_n$. The transfer
to level $n+1$ takes place during $[2T_n,2.3T_n]$. The gap between
these two intervals allows us to correct an error before it can
affect the next level. In the linearized problem we adjust the
coefficient for each receiving mode so that its error vanishes
at $1.8T_n$.
The resulting right inverse, including the adjustments, has norm
bounded by a polynomial in $J$ \cite[Proposition~4.4]{C}.\\\\
To produce the function $\kappa(t)$, we first approximate it on
the time scale of the given level by a trigonometric polynomial.
Each harmonic is to come from a separate group of axial Birkhoff
coordinates. The vertical frequencies already satisfy $j_y+k_y=\ell_y$. For each
group we choose integer indices $f_i$ and signs
$\epsilon_i\in\{-1,1\}$ such that
\[
 \sum_i\epsilon_i=1,\qquad
 \sum_i\epsilon_i f_i=j_x+k_x-\ell_x,\qquad
 \sum_i\epsilon_i f_i^2=|j|^2+|k|^2-|\ell|^2 .
\]
In the monomial containing $w_jw_k\overline{w_\ell}$, the axial
coordinate at $f_i$ occurs conjugated if $\epsilon_i=1$ and
unconjugated if $\epsilon_i=-1$. The three identities express
balance of charge, horizontal momentum and kinetic energy.\\\\
One must also show that the coefficient of this monomial in the
transformed Hamiltonian does not vanish. We vary one action to
match the frequency of the harmonic and a different complex
coordinate to match its coefficient. A difficulty here is that the
high modes themselves change the axial actions. The frequency
matching has to hold at the limiting values of these actions,
which we determine together with the trajectory
\cite[\S\S4--5, 7]{C}.\\\\
There remain all the other modes on $\Z\times N\Z$. A normal form
makes their forcing exponentially small in $J$, but the transfer
takes exponentially long. We must therefore control the linearized
evolution. The terms coupling a variation to its complex conjugate
can change its squared norm. For exchanges of vertical frequencies
we estimate these terms on whole invariant blocks of a truncated
matrix. Interactions with a low axial mode lead to a transverse
spectral problem in which both the period and the dimension grow.
By varying a fixed number of axial actions we move an entire
spectral subspace in one direction. The exponent in the resulting
inverse bound is independent of the dimension \cite[\S\S3, 6]{C}.

\section{From finite cascades to a single solution}

Suppose we have carried out one extension \eqref{extension}.
Write $U\coloneqq U_J$, $\widetilde A\coloneqq\widetilde A_J$ and
$v_*\coloneqq U-\widetilde A$. We would like to apply the same
construction to $\widetilde A$ and keep the transfer that produced
it. The new solution $B$ starts as close to $\widetilde A(0)$ as
we wish, but $B(t)$ need not stay close to $\widetilde A(t)$.
Even on the axis, a small change in angular velocity produces a
phase difference that grows linearly in time.\\\\
The difference $v_*$, however, decays exponentially. This suggests
recovering it along the new solution $B$. We seek a
function $v$ with Fourier support in the lattice $\Z\times N\Z$
of $U$, such that $B+v$ solves \eqref{nls} and $v$ decays at
infinity. For a sufficiently large time $t_*$ we solve on the
half-line $[t_*,\infty)$ the equation
\[
 (i\partial_t+\Delta)v-2|B|^2v-B^2\bar v
           =2B|v|^2+\bar Bv^2+|v|^2v .
\]
The first extension singles out finitely many components of
$v_*(t_*)$ to be kept fixed. More precisely, for suitable smooth
test functions $\psi_1,\ldots,\psi_D$ on $\T^2$ let
\[
 \mathcal L_j(f)\coloneqq\operatorname{Re}\int_{\T^2} f\,\overline{\psi_j}\,d\mu,
 \qquad 1\le j\le D .
\]
We impose $\mathcal L_j(v(t_*))=\mathcal L_j(v_*(t_*))$ for each
$j$ and require exponential decay at infinity. The first extension
provides these functionals and an inverse for the linear problem in
exponentially weighted spaces. The estimates hold for all phases
on $\mathcal T_{\widetilde A}$. They persist along $B$ because its
Fourier support lies in a suitably finer vertical sublattice and it
stays close to this torus in $\A^1$
\cite[Lemma~2.2 and Proposition~7.1]{C}.\\\\
In the equation for $v-v_*$, every term involving the discrepancy
$B-\widetilde A$ in the forcing also contains a decaying factor.
It therefore suffices to approximate the particular trajectory
$\widetilde A$ on a bounded time interval. Having found $v$ on
$[t_*,\infty)$, we continue $B+v$ back to time zero. Its initial
value can be made as close to $U(0)$ as we please in any prescribed
finite number of Sobolev norms. With several extensions we recover
the differences in reverse order, beginning with the most recent
one \cite[Proposition~2.3 and Lemma~2.4]{C}.\\\\
Let $V_q$ denote the solution obtained after $q$ steps. We can
make the successive changes in the initial data so small that
\[
 \sum_{q=1}^{\infty}\|V_{q+1}(0)-V_q(0)\|_{H^{q+4}}<\infty .
\]
In particular $u_0\coloneqq\lim_{q\to\infty} V_q(0)$ exists in
$C^\infty(\T^2)$.\\\\
It remains to keep the lower bounds from the earlier steps for
all future times. On bounded time intervals this follows from
smooth convergence. For large times the recovered differences
are uniformly small, and here we use the bound for every phase
on the terminal torus. At each step there are only finitely many
earlier coefficients to consider. For each of them the successive
losses can be made summable \cite[Proposition~2.6]{C}.

\subsection*{Two modes at each level}
At step $q$ we use $\sigma\coloneqq1+1/q$ in \eqref{extension}
and let $m$ tend to infinity with $q$. Following \cite[\S7.3]{C},
we take
\[
 \theta_q\coloneqq\min\{10^{-5},(\log 2)/(64q)\},\qquad
 \alpha_q\coloneqq\sqrt{\theta_q}.
\]
This is the choice of $\alpha_q$ in \eqref{intervals}. Let $J_q$
be the depth of the cascade at this step. For brevity we write
$J\coloneqq J_q$, $\theta\coloneqq\theta_q$,
$a\coloneqq\theta/(200(m+1))$ and suppress the dependence of the
other parameters on $q$. For every $n$ we choose a transverse
frequency $k_{\tr}$ and an axial frequency $k_{\ax}$, both of size
comparable to $L_n$. The pair depends on $q$ and $n$.
By \cite[(8.2)]{C}, the limiting solution $u$ satisfies, with
$C_q>0$ independent of $n$ and $J$,
\begin{equation}\label{pair}
 \begin{aligned}
 \max_{k\in\{k_{\tr},k_{\ax}\}} |k|\,|\widehat u(t,k)|
    &\ge \tfrac12 J^{-C_q} L_n r_n &&(t\ge 7T_n/4),\\
 |k_{\ax}|\,|\widehat u(t,k_{\ax})|
    &\ge \tfrac12 J^{-C_q} L_n r_n &&(t\ge 7T_n/2).
 \end{aligned}
\end{equation}
We allow $C_q$ to absorb all polynomial losses at this step,
including the cost of dividing the amplitude among the copies.
We then take $J$ large enough that $C_q\log J\le\theta J/q$.
At the last level, set $t_q\coloneqq 7T_J/4$ and
$k_q\coloneqq k_{\ax}$. Since $\theta-\log\tau<(\log2)/(8q)$
by \cite[\S7.5]{C}, the second bound gives \eqref{mode}.

\section{Growth rates and energy transfer}

To determine the rate of growth we need to know how soon the
$H^s$ norm becomes large. The exponential convergence of $U_J$
to $\widetilde A_J$ for fixed $J$ gives little information about
this time as $J$ increases. The first bound in \eqref{pair} already
holds when the transfer reaches the last level, while the energy
may still be in the transverse modes.\\\\
The exponent $s-1$ comes from the factor $2^{n/2}$ common to
the frequency $L_n$ and the time $T_n$. Indeed, at the last level
\eqref{scales} and \eqref{clock} give
\[
 \log t_q=(\tfrac12\log2+2\theta-6a/5)J+\log(7/4),\qquad
 \log L_J=(\tfrac12\log2+a)J+O_q(\log J).
\]
The error is at most $C_q\log J\le\theta J/q$ in absolute value.
As $q\to\infty$, the parameters $\theta,a,-\log\tau$ tend to zero.
Hence $L_J=t_q^{1+o(1)}$ and $L_J r_J=t_q^{o(1)}$.
The first line of \eqref{pair} gives
$\Hs{u(t)}\ge t_q^{s-1-o(1)}$ on the whole half-line $t\ge t_q$.\\\\
For the upper bound we need the full norm, but only up to time
$t_q^q$. Since this time is fixed before the next step, smooth
dependence on the initial data allows us to preserve the bound
$\Hs{u(t)}\lesssim_s t_q^{s-1+1/q}$ on $[0,t_q^q]$ for fixed
$s>1$ and all large $q$ \cite[\S8.1]{C}. This gives the second
line of \eqref{intervals}.\\\\
For $t_q^{\alpha_q}\le t\le t_q$ we use the intermediate levels.
Choose the largest $n$ for which $7T_n/4\le t$.
Then $T_n\asymp t$. With the choices in \cite[\S8.1]{C},
\[
 \log L_n=\log t+O(\theta J),\qquad
 \log(J^{-C_q}L_nr_n)=O(\theta J).
\]
Both errors are $o(\log t)$ uniformly, since
$\log t\ge\sqrt{\theta_q}\log t_q$. The first line of \eqref{intervals}
now follows from \eqref{pair} and Theorem~\ref{all}.

\subsection*{Kinetic energy above a threshold}
Growth in a single mode above $R$ can be offset by losses in
other modes above $R$. For the last transfer we can compute the
net change in $E_{\ge R}$.\\\\
Take $J$ odd and choose $\xi_*$ with
$|\operatorname{Im}\xi_*/\operatorname{Re}\xi_*-6/7|<1/J$.
In units of $L_J$, the two diagonal lengths at the last level
tend to $6/\sqrt{85}$ and $7/\sqrt{85}$. The corresponding axial
lengths tend to $\sqrt2$ times these values. Of the modes at this
level only the diagonals lie inside the circle of radius
$R\coloneqq0.9L_J$. During the central part of the reference pulse
the fraction of the last level's kinetic energy outside this
circle is, to leading order,
$\phi_{\tr}(\zeta)^2+\phi_{\ax}(\zeta)^2=1-1/(2\cosh^2\zeta)$.
For the full solution, Proposition~8.3 of \cite{C} gives
\[
 \frac{1}{8(L_Jr_J)^2}
 \left(E_{\ge R}\big(\tfrac95 T_J\big),E_{\ge R}(3T_J),
                          E_{\ge R}\big(\tfrac72 T_J\big)\right)
       \longrightarrow (1,\tfrac12,1)
                      \qquad(q\to\infty).
\]
Thus about half the kinetic energy that has just crossed the
circle returns inside it and then passes out again. The sum in
$E_{\ge R}$ includes \emph{all} frequencies outside the circle.\\\\
The same two lengths enter the profile of the full Sobolev norm.
Set $c_s\coloneqq(36/85)^s+(49/85)^s$. By \cite[Corollary~8.4]{C}
we can arrange that, for each fixed $s>1$ and $\zeta\in\R$,
at time $t=(3+\zeta/(\Lambda J))T_J$ we have
\[
 \frac{\Hs{u(t)}^2}{8L_J^{2s}r_J^2}
 \longrightarrow \phi_{\tr}(\zeta)^2+c_s\big(\phi_{\diag}(\zeta)^2
                                   +2^{s-1}\phi_{\ax}(\zeta)^2\big)
 \quad(q\to\infty).
\]

\subsection*{The transverse modes}
We can also determine the time integrability of the transverse
part of $u$. Subtract the average in $y$ and write
\[
 \begin{aligned}
 u_\perp(t,x,y)&\coloneqq u(t,x,y)
         -\frac{1}{2\pi}\int_{\T}u(t,x,y')\,dy',\\
 \|u_\perp(t)\|_{\A^\eta}
   &=\sum_{\substack{k\in\Z^2\\ k_y\ne0}}(1+|k|)^\eta|\widehat u(t,k)|.
 \end{aligned}
\]
The same solution can be chosen to satisfy, simultaneously for
$1\le p<\infty$ and $0\le\eta\le1$,
\[
     \int_0^\infty\|u_\perp(t)\|_{\A^\eta}^p\,dt<\infty
      \quad\Longleftrightarrow\quad
        p\ge2\quad\text{and}\quad\eta\le1-1/p .
\]
The time spent at level zero rules out $p<2$ even for $\eta=0$.
The last level rules out $\eta>1-1/p$. At the common endpoint,
$\|u_\perp(t)\|_{\A^{1/2}}$ is square integrable in time and is
$o(t^{-1/2})$ as $t\to+\infty$ \cite[Proposition~8.7]{C}.

\section{The upper bound for arbitrary smooth data}

For integers $s\ge2$, the modified energy estimate of Planchon,
Tzvetkov and Visciglia \cite[Theorem~1.1]{PTV} gives the exponent
$s-1+\eps$ on the square torus for any $\eps>0$.
We describe how a lattice estimate in \cite[Appendix~B]{C}
removes the loss of $\eps$. It suffices to treat real $s\ge2$,
since interpolation with the energy bound covers $1<s<2$.\\\\
The quartic correction to the energy is chosen to cancel the
contributions of the two largest frequencies. Fix four frequencies
$\xi_1,\ldots,\xi_4\in\Z^2$ satisfying
$\xi_1+\xi_2=\xi_3+\xi_4$. Put
$\boldsymbol\xi\coloneqq(\xi_1,\xi_2,\xi_3,\xi_4)$ and
$a_j\coloneqq\widehat u(t,\xi_j)$ for $1\le j\le4$.
Let $\pi$ range over the permutations of $\{1,2,3,4\}$ that
order the frequencies by decreasing length, allowing all orders
in case of ties. With the signs of the corresponding factors, put
\[
 R_j\coloneqq\langle\xi_{\pi(j)}\rangle,\qquad
 \sigma_j\coloneqq
 \begin{cases}
   1 & \text{if }\pi(j)\le 2,\\
  -1 & \text{if }\pi(j)>2 .
 \end{cases}
\]
Thus $R_1\ge R_2\ge R_3\ge R_4$. Taking the arithmetic mean
over these permutations, define
\[
 m_s(\boldsymbol\xi)\coloneqq\operatorname{avg}_{\pi}
 \frac{\sigma_1R_1^{2s}+\sigma_2R_2^{2s}}
      {\sigma_1R_1^2+\sigma_2R_2^2}.
\]
When the denominator vanishes we use the value $sR_1^{2s-2}$
before averaging.
For a constant $C_0>0$ to be chosen, set
\[
 E_s^{\mathrm{mod}}(t)\coloneqq C_0+\Hs{u(t)}^2+
 \frac12\sum_{\xi_1+\xi_2=\xi_3+\xi_4}
 m_s(\boldsymbol\xi)\,a_1a_2\overline{a_3a_4}.
\]
Choosing $C_0$ sufficiently large in terms of $s$ and $\|u_0\|_{H^1}$
ensures that $E_s^{\mathrm{mod}}(t)\ge1$ for all $t$.
The quartic part of its derivative has a multiplier bounded by
$C_s R_1^{2s-2}R_3^2$. Since $R_1\le3R_2$ by momentum conservation,
\[
 R_1^{2s-2}R_3^2\lesssim_s
 R_1^{s-1/2}R_2^{s-1/2}\,R_3\,\frac{R_3}{R_1}.
\]
The factor $R_3/R_1$ is important when summing over lattice
points. By symmetry suppose that $\langle\xi_4\rangle=R_4$. Under free
evolution for time $h$ the product $a_1a_2\overline{a_3a_4}$
acquires the factor $e^{i\Omega h}$, where
\[
 \Omega\coloneqq|\xi_3|^2+|\xi_4|^2-|\xi_1|^2-|\xi_2|^2
              =2(\xi_1-\xi_4)\cdot(\xi_2-\xi_4).
\]
Fix $\Omega\in2\Z$ and a dyadic scale $K\in\{1,2,4,\ldots\}$.
On the band $K\le R_4<2K$, summing first with $\xi_4$ fixed and
then using Cauchy--Schwarz in $\xi_4$ costs $K$. With the weight
$R_3/R_1$, Lemma~B.1 of \cite{C} bounds the norm of the four-linear
form on square-summable sequences by a constant times
$(1+|\Omega|/2)^{1/16}K^{7/8}$. One derivative on the last factor
now leaves $K^{-1/8}$, summable over dyadic $K$.\\\\
To sum over $\Omega$, we average the energy over a short time
interval. Let $\chi$ be a smooth nonnegative function of integral
one supported in a sufficiently small neighborhood of zero and set
\[
 E_s^{\mathrm{av}}(t)\coloneqq\int_{\R}\chi(h) E_s^{\mathrm{mod}}(t+h)\,dh .
\]
Once the free evolution has been factored out, a little regularity
in time of the four remaining factors suffices to exploit the
oscillation $e^{i\Omega h}$. The sextic terms are of lower order
and can be estimated directly. The resulting bounds are
\[
 E_s^{\mathrm{av}}(t)\asymp 1+\Hs{u(t)}^2,\qquad
 \left|\frac{d}{dt}\big(E_s^{\mathrm{av}}(t)\big)^{1/(2(s-1))}\right|\lesssim 1 .
\]
Integrating in either time direction gives the bound in Theorem~\ref{all}.

\subsection*{Acknowledgment}
The author used Codex to draft and revise this note.

\end{document}